\documentclass[11pt,a4paper]{amsart}
\usepackage[T1]{fontenc}
\usepackage[utf8]{inputenc}
\usepackage{lmodern,microtype}
\usepackage[margin=30mm]{geometry}
\usepackage{amsmath,amssymb,mathtools}
\usepackage{tikz-cd}
\usepackage[colorlinks=true,linkcolor=blue,citecolor=blue,urlcolor=blue]{hyperref}
\hypersetup{
 pdftitle={The exact Schwarz genus of the braid covering},
 pdfsubject={Schwarz genus, geometric descent, and the braid covering},
 pdfkeywords={braid groups, configuration spaces, Schwarz genus, finite coverings, Freudenthal suspension, local coefficients}
}
\usepackage[textsize=footnotesize,textwidth=2.7cm]{todonotes}
\usepackage{soul}
\usepackage{xcolor}
\sethlcolor{yellow}
\soulregister\cite7
\soulregister\citep7
\soulregister\citet7

\newcommand{\C}{\mathbb C}
\newcommand{\Z}{\mathbb Z}
\newcommand{\F}{\mathbb F}
\newcommand{\Sym}{\mathfrak S}
\newcommand{\Br}{\mathrm{Br}}
\newcommand{\ba}{\boldsymbol a}
\colorlet{mariocolor}{red!75!black}
\colorlet{filippocolor}{orange!75!black}

\DeclareMathOperator{\Conf}{Conf}
\DeclareMathOperator{\Coind}{Coind}
\DeclareMathOperator{\sgn}{sgn}
\DeclareMathOperator{\im}{im}
\DeclareMathOperator{\id}{id}

\newcommand{\tr}{\operatorname{tr}}
\newtheorem{theorem}{Theorem}[section]
\newtheorem{lemma}[theorem]{Lemma}
\newtheorem{proposition}[theorem]{Proposition}
\newtheorem{corollary}[theorem]{Corollary}
\theoremstyle{remark}
\newtheorem{remark}[theorem]{Remark}
\numberwithin{equation}{section}
\makeatletter
\@ifundefined{subjclassname@2020}{%
  \@namedef{subjclassname@2020}{\textup{2020} Mathematics Subject Classification}%
}{}
\makeatother
\title[The exact genus of the braid covering]
{The exact Schwarz genus and homological genus of the braid covering}
\date{\today}
\author{Filippo Gianluca Callegaro}
\address{Dipartimento di Matematica, Università di Pisa, Italy.} \email{callegaro@dm.unipi.it}
\thanks{The authors acknowledge INdAM/GNSAGA}
\author{Mario Salvetti}
\address{Dipartimento di Matematica, Università di Pisa, Italy.} \email{mario.salvetti@unipi.it}

\begin{document}
\raggedbottom
\begin{abstract}
%\mario{prova!} \filippo{prova!} 
Let $q_n$ be the covering that forgets the ordering of $n$ distinct points in the complex plane. We determine both the Schwarz genus and the homological genus of $q_n$ and show that Vassiliev's lower bound is sharp for every $n$. To establish the upper bound, we choose, for each prime $p\le n$, a Young subgroup of index prime to $p$. Over the corresponding covering, the problem of finding a section of the fiberwise join reduces to the same problem over a product of configuration spaces. To descend the resulting sections, we use a B\'ezout combination of sheets to construct a family of sphere maps of degree one. Freudenthal's suspension theorem then allows us to lift a section cell by cell within the required dimension range. As an intermediate result of independent interest, we also obtain integral annihilators for the images of the homomorphisms induced by the classifying map in both homology and cohomology with arbitrary local coefficients.

\end{abstract}
\maketitle

\section{Introduction and main results}\label{sec:introduction}

For $n\ge1$, we consider the configuration spaces
\[
 X_n=\Conf_n(\C)=\{(z_1,\ldots,z_n)\in\C^n:z_i\ne z_j\text{ if }i\ne j\},
 \qquad C_n=X_n/\Sym_n.
\]
The quotient map $q_n:X_n\to C_n$ is a principal $\Sym_n$-cover.
Its \emph{Schwarz genus} $g(q_n)$ is the least integer $k$ such that
$C_n$ can be covered by $k$ open sets over each of which $q_n$ admits
a continuous section. Each section trivializes the covering over its
domain. We use the unreduced convention, so a trivial covering of a
nonempty space has genus one.

The space $C_n$ parametrizes monic complex polynomials of degree $n$
with distinct roots. A local section of $q_n$ is a continuous choice
of an ordering of the roots. Thus the genus counts the open domains needed for local
orderings.
Moreover, $C_n$ is a $K(\Br_n,1)$ with a finite CW model of dimension
$n-1$ \cite{Salvetti,SalvettiArtin}. The join of $m+1$ copies of a
nonempty discrete space is $(m-1)$-connected. Consequently, over an
$m$-dimensional CW complex, the $(m+1)$-fold fiberwise join of a covering
admits a section by cellular extension. For $m=n-1$, Schwarz's join
criterion \eqref{eq:join-criterion} gives
\begin{equation}\label{eq:dimension-bound}
 g(q_n)\le n.
\end{equation}
For $n=1$, we have $X_1=C_1=\C$ and $\Sym_1=\Br_1=1$.

For a prime $p$, let $D_p(n)$ denote the sum of the base-$p$ digits
of $n$, and set
\begin{equation}\label{eq:digit-minimum}
 s(n)=\min_{p\text{ prime}}D_p(n).
\end{equation}
For $n\ge2$, it suffices to take the minimum over primes $p\le n$,
since $D_p(n)=n$ for $p>n$. In this range, $s(n)=1$ if and only if $n$ is a prime power.

Our
main result exactly determines the genus in every degree.

\begin{theorem}\label{thm:schwarz}
For every $n\ge1$,
\begin{equation}\label{eq:exact-genus}
 \boxed{g(q_n)=n-s(n)+1.}
\end{equation}
\end{theorem}

\begin{corollary}\label{cor:genus-values}
For $n\ge2$, the genus attains its maximum value $n$ if and only if
$n$ is a prime power. If $s(n)=2$, then $g(q_n)=n-1$. In particular,
\[
 g(q_{2p^k})=2p^k-1
 \qquad(p\text{ an odd prime},\ k\ge1).
\]
\end{corollary}

In his work on the topological complexity of algorithms, Smale related
the problem of finding the roots of a polynomial to the genus of the
covering $q_n$ \cite{Smale}. Vassiliev proved the lower bound
$g(q_n)\ge n-s(n)+1$ \cite[Theorem~2.1]{Vassiliev}.
See also \cite[pp.~447--448]{Roth} and \cite[Theorem~9]{Karasev}.
For prime powers, this bound gives equality in \eqref{eq:dimension-bound}.
De Concini, Procesi and Salvetti showed that $g(q_6)=5$ \cite{DCPS}.
For $n\ge2$, Arone proved that $g(q_n)<n$ if $n$ is neither a prime
power nor twice a prime power, or if $n=2p$ for an odd prime $p$
\cite[Theorems~1.4--1.5]{Arone}. Analogous coverings for other
irreducible Coxeter groups were studied by De Concini and Salvetti
in the finite case \cite{DecSal} and by Moroni, Salvetti and Villa in
the affine case \cite{MSV}.

To prove the upper bound, fix a prime $p\le n$. The base-$p$ expansion
of $n$ expresses it as a sum of $D_p(n)$ powers of $p$, counted with
multiplicity. We take these powers as the block sizes of a Young
subgroup of $\Sym_n$. The corresponding covering $u_p:Y_p\to C_n$
has degree prime to $p$. The classifying map of the pullback $u_p^*q_n$
factors up to homotopy through a product of configuration spaces.
This product has a CW model of dimension $n-D_p(n)\le n-s(n)$.
The $(n-s(n)+1)$-fold fiberwise join of the corresponding principal
covering therefore admits a section over the product. Pulling it
back gives the required section over $Y_p$.

For each prime $p\le n$
the degree of $u_p$ is prime to $p$, so the degrees have greatest
common divisor one. Proposition~\ref{prop:geometric-descent} shows
that these sections descend to $C_n$ in the \emph{metastable range},
namely when the base has a CW model of dimension at most $2r+1$
and the fiber of the join is $r$-connected, with $r\ge1$.
In the proof, a B\'ezout identity for the degrees specifies
how many copies of each covering to take and which sign to assign to
each copy. Each sheet contributes a local degree of $+1$ or $-1$ to
a sphere map on each fiber. These local degrees sum to one, and the
construction is compatible with the permutations of the sheets induced
by monodromy. For the braid covering with $n\ge3$, we take
$r=n-s(n)-1$, so the dimension condition $n-1\le 2r+1$ reduces to
$2s(n)\le n$.

The same factorization yields integral information about the classifying
map $c_n:C_n\to B\Sym_n$ of $q_n$. Let
$\rho_n:\Br_n\twoheadrightarrow\Sym_n$ be the permutation homomorphism.
For a left $\Z[\Sym_n]$-module $M$, we also write $M$ for the associated
local system on $B\Sym_n$ and its pullbacks. We impose no finiteness
condition on $M$. Set
\begin{equation}\label{eq:delta}
 \Delta_{n,r}=\gcd_{\substack{a_1+\cdots+a_r=n\\a_i\ge1}}
 \frac{n!}{a_1!\cdots a_r!},\qquad 1\le r\le n.
\end{equation}
For $m\ge1$, let $v_p(m)$ denote the exponent of $p$ in the prime
factorization of $m$.

\begin{theorem}\label{thm:annihilators}
For every $\Z[\Sym_n]$-module $M$, every $1\le r\le n$, and every
$j>n-r$, the integer $\Delta_{n,r}$ annihilates the images of both maps
\begin{equation}\label{eq:maps}
 \begin{aligned}
 \rho_n^*&:H^j(\Sym_n;M)\longrightarrow H^j(\Br_n;M),\\
 (\rho_n)_*&:H_j(\Br_n;M)\longrightarrow H_j(\Sym_n;M).
 \end{aligned}
\end{equation}
For every prime $p$,
\begin{equation}\label{eq:valuation}
 v_p(\Delta_{n,r})=
 \max\left\{0,\left\lceil\frac{r-D_p(n)}{p-1}\right\rceil\right\}.
\end{equation}
\end{theorem}

The identity \eqref{eq:valuation} is due to Ando, Hopkins and Strickland
\cite[Proposition~3.16 and Appendix~A]{AHS}. In Section~\ref{sec:arithmetic}
we give a proof using digit sums. For $n\ge2$ and $r=2$, the formula
reduces to
\begin{equation}\label{eq:binomial-gcd}
 \Delta_{n,2}=\gcd_{1\le a<n}\binom na
 =\begin{cases}
 p,& n=p^k\text{ for some prime }p\text{ and }k\ge1,\\
 1,& n\text{ is not a prime power}.
 \end{cases}
\end{equation}

For a fixed $\Z[\Sym_n]$-module $M$, define the \emph{homological
$M$-genus} $h_M(q_n)$ to be the least integer $k\ge1$ such that
$\rho_n^*$ with coefficients in $M$ vanishes in every degree $j\ge k$.
The \emph{homological genus} is $h(q_n)=\sup_M h_M(q_n)$, where $M$
ranges over all $\Z[\Sym_n]$-modules. Equivalently, $h(q_n)$ is one
more than the largest degree in which $\rho_n^*$ is nonzero for some
$M$ \cite[Part~I, Chapter~V, \S3, Definition~16]{Schwarz}.
One always has $h(q_n)\le g(q_n)$
\cite[Part~I, Chapter~IV, \S2, Theorem~$12'$]{Schwarz}.

For $n\ge4$, applying Schwarz's cohomological criterion
\cite[Part~I, Chapter~V, \S3, Theorem~16]{Schwarz} to an
$(n-1)$-dimensional CW model of $C_n$ gives
\[
 g(q_n)<n\quad\Longleftrightarrow\quad h(q_n)<n.
\]
See also \cite[Theorem~2.2]{DCPS} and \cite[Theorem~1.1]{Arone}.
For $n=1,2,3$, both genera equal $n$, as follows from
Theorem~\ref{thm:homological} and $h(q_n)\le g(q_n)\le n$.

If $n\ge2$ is not a prime power, then $\Delta_{n,2}=1$ by
\eqref{eq:binomial-gcd}. Theorem~\ref{thm:annihilators} with $r=2$
therefore gives $h(q_n)<n$, and the criterion yields $g(q_n)<n$.
To obtain the sharp upper bound, we combine the geometric descent
argument of Proposition~\ref{prop:geometric-descent} with the identity
$\Delta_{n,s(n)}=1$ of Corollary~\ref{cor:coprime}.

We also determine the homological genus of $q_n$.

\begin{theorem}\label{thm:homological}
For every $n\ge1$ and every $\Z[\Sym_n]$-module $M$, both maps
in \eqref{eq:maps} vanish whenever $j>n-s(n)$. Moreover,
\begin{equation}\label{eq:homological-genus}
 h(q_n)=n-s(n)+1.
\end{equation}
For $n\ge2$, there is a finite-dimensional coinduced module over a prime
field for which $\rho_n^*$ is nonzero in degree $n-s(n)$.
\end{theorem}

Combining Theorems~\ref{thm:schwarz} and~\ref{thm:homological}, we obtain
\[
 g(q_n)=h(q_n)\qquad(n\ge1).
\]

To prove the lower bound for $h(q_n)$, we choose a prime $p$ for which
$D_p(n)=s(n)$. We take the external product of Vassiliev's classes
with sign coefficients on the prime-power blocks. This gives a class in
the cohomology of the corresponding Young subgroup. Shapiro's lemma
then gives a class on $\Sym_n$ with coinduced coefficients whose
pullback to $\Br_n$ is nonzero in degree $n-s(n)$. Since
$h(q_n)\le g(q_n)$, this also recovers Vassiliev's lower bound for
the Schwarz genus.

\bigskip

Shortly before posting this paper, we learned that Baris~\cite{baris2026} had independently obtained a formula for the Schwarz genus of configuration spaces in $\mathbb{R}^D$ for all $D\geq 2$.
%The planar Schwarz genus formula also appears in Baris’s work, which treats configurations in every Euclidean dimension at least two. 
Our results go beyond the genus calculation: we give explicit degree-by-degree integral annihilators for the images of the classifying map in homology and cohomology with arbitrary local coefficients, and construct explicit coefficient systems that detect the last nonzero cohomological degree, thereby determining the homological genus.

\bigskip

Sections~\ref{sec:transfer} and~\ref{sec:arithmetic} describe the transfer
maps and compute the greatest common divisor of the subgroup indices.
Section~\ref{sec:homological} constructs the class that detects the
homological genus. In Section~\ref{sec:stable} we prove a descent theorem
for sections over finite coverings whose degrees have greatest common
divisor one. We apply this theorem to the fiberwise join of $q_n$ in
Section~\ref{sec:exact}. Section~\ref{sec:examples} gives examples.
In particular, we show that $g(q_{18})=17$, providing a counterexample
to Arone's conjecture \cite[Conjecture~1.6]{Arone}.

%Shortly before posting this paper, we learned that Baris~\cite{baris2026} had independently obtained a formula for the Schwarz genus of configuration spaces in $\mathbb{R}^D$ for all $D\geq 2$. Its planar case is our Theorem~1.1. Our approach also yields integral annihilators for the images of the classifying map in homology and cohomology with arbitrary local coefficients (Theorem~1.3), as well as explicit coefficient modules that detect the homological genus (Proposition~4.2).

\section*{Declaration on the use of AI}
The authors had previously obtained weaker versions of Theorems~\ref{thm:schwarz} and~\ref{thm:annihilators} using similar methods based on two-block Young subgroups of $\Sym_n$. In particular, they already knew that, for $n\geq 2$, $g(q_n)=n$ if and only if $n$ is a prime power, and had established the case $r=2$ of Theorem~\ref{thm:annihilators}.
During the preparation of this paper, ChatGPT (OpenAI) helped the authors extend their approach to Young subgroups with an arbitrary number of blocks and determine the exact values of both the Schwarz genus and the homological genus. 
The authors independently verified all mathematical arguments and results and checked the accuracy and relevance of the references. They take full responsibility for the content of the paper.

%\section*{AI-declaration}
%During the preparation of this work, the authors used ChatGPT (OpenAI) as an auxiliary tool to investigate selected mathematical questions, explore possible approaches to their solution, and analyse relevant literature and bibliographical references. The authors independently assessed and verified all mathematical arguments and results, as well as the accuracy and relevance of the references included in the paper, and take full responsibility for the contents of the work.

\section{Transfer and the Young-subgroup factorization}\label{sec:transfer}

All spaces in the general statements are assumed to be paracompact Hausdorff and of
CW homotopy type. The configuration spaces and finite quotients used here satisfy these
conditions.

The following is the transfer identity with local coefficients \cite[III.9(E),
Proposition~9.5(ii)]{Brown}. We give the chain-level argument to fix conventions.

\begin{lemma}[Transfer with local coefficients]\label{lem:transfer}
Let $u:B'\to B$ be a finite covering of
degree $N$, and let $L$ be a local system of abelian groups on $B$. There are homomorphisms
\[
\tr_u:H^j(B';u^*L)\to H^j(B;L),\qquad
t_u:H_j(B;L)\to H_j(B';u^*L)
\]
such that
\[
\tr_u\circ u^*=N\,\id,\qquad u_*\circ t_u=N\,\id.
\]
\end{lemma}

\begin{proof}
For a singular simplex in $B$, its $N$ lifts to $B'$ have pulled-back coefficient fibers
canonically identified with the coefficient fiber downstairs at the initial vertex. Summing a
cochain over these lifts defines $\tr_u$. Lifting a chain to all sheets, with the same
coefficients under these identifications, defines $t_u$. Lifting respects faces and parallel
transport, so both constructions commute with the differentials. The two stated compositions
give $N$ copies of the original cochain or chain.
\end{proof}

Let $\ba=(a_1,\ldots,a_r)$ be a positive composition of $n$, and put
\[
H_{\ba}=\Sym_{a_1}\times\cdots\times\Sym_{a_r}\leq\Sym_n,
\qquad N_{\ba}=\frac{n!}{a_1!\cdots a_r!}.
\]
The subgroup preserves $r$ fixed blocks of labels. The quotient $Y_{\ba}=X_n/H_{\ba}$ parametrizes
labeled blocks $(R_1,\ldots,R_r)$ of pairwise disjoint subsets of $\C$, unordered within each block,
with $|R_i|=a_i$. There are maps
\[
\begin{aligned}
u_{\ba}:Y_{\ba}&\longrightarrow C_n,
& (R_1,\ldots,R_r)&\longmapsto\bigcup_iR_i,\\
f_{\ba}:Y_{\ba}&\longrightarrow\prod_{i=1}^r C_{a_i},
& (R_1,\ldots,R_r)&\longmapsto(R_1,\ldots,R_r).
\end{aligned}
\]
The first is a covering of degree $N_{\ba}$. The target of the second allows points belonging to
different blocks to coincide.

\begin{lemma}\label{lem:factorization}
For each $i$, let $c_{a_i}:C_{a_i}\to B\Sym_{a_i}$ be the classifying
map of the principal $\Sym_{a_i}$-cover $q_{a_i}:X_{a_i}\to C_{a_i}$.
Under the identification $\prod_i B\Sym_{a_i}\cong BH_{\ba}$, we map
this product to $B\Sym_n$ by $Bi_{\ba}$, induced by the inclusion
$i_{\ba}:H_{\ba}\hookrightarrow\Sym_n$. Then the diagram
\[
\begin{tikzcd}[column sep=large,row sep=large]
Y_{\ba}\arrow[r,"f_{\ba}"]\arrow[d,"u_{\ba}"']
&\displaystyle\prod_iC_{a_i}\arrow[d,"Bi_{\ba}\circ\prod_i c_{a_i}"]\\
C_n\arrow[r,"c_n"']&B\Sym_n
\end{tikzcd}
\]
commutes up to homotopy.
\end{lemma}

\begin{proof}
The product of the quotient maps $q_{a_i}$ is a principal $H_{\ba}$-cover.
Writing $\pi_{\ba}:X_n\to Y_{\ba}$ for the quotient map, we have a
pullback square
\[
\begin{tikzcd}[column sep=large,row sep=large]
X_n\arrow[r,"s_{\ba}"]\arrow[d,"\pi_{\ba}"']
\arrow[dr,phantom,"\lrcorner",very near start]
& \displaystyle\prod_i X_{a_i}\arrow[d,"\prod_i q_{a_i}"]\\
Y_{\ba}\arrow[r,"f_{\ba}"'] & \displaystyle\prod_i C_{a_i}.
\end{tikzcd}
\]
Here $s_{\ba}$ splits an ordered configuration into its ordered blocks.
Over $(R_1,\ldots,R_r)\in Y_{\ba}$, a lift through the product cover
is a choice of ordering of each $R_i$. Since the blocks are disjoint,
concatenating these orderings gives a unique point of $X_n$ over
$(R_1,\ldots,R_r)$. Thus the induced map to the pullback is
$H_{\ba}$-equivariant and bijective on fibers, hence an isomorphism of covers.

To extend the structure group along $i_{\ba}$, form the principal right
$\Sym_n$-cover $X_n\times_{H_{\ba}}\Sym_n\to Y_{\ba}$.
Using right actions, this is the quotient of $X_n\times\Sym_n$ by
$(x\cdot h,\sigma)\sim(x,i_{\ba}(h)\sigma)$ for $h\in H_{\ba}$.
Its projection is $[x,\sigma]\mapsto\pi_{\ba}(x)$, and the right
$\Sym_n$-action is multiplication on the second factor.
The second pullback square is
\[
\begin{tikzcd}[column sep=large,row sep=large]
X_n\times_{H_{\ba}}\Sym_n
\arrow[r,"{[x,\sigma]\mapsto x\cdot\sigma}"]\arrow[d]
\arrow[dr,phantom,"\lrcorner",very near start]
& X_n\arrow[d,"q_n"]\\
Y_{\ba}\arrow[r,"u_{\ba}"'] & C_n.
\end{tikzcd}
\]
Indeed, the top map respects the quotient relation because the
$H_{\ba}$-action on $X_n$ is the restriction of the $\Sym_n$-action.
Given $(y,z)\in Y_{\ba}\times_{C_n}X_n$, choose $x\in X_n$ with
$\pi_{\ba}(x)=y$. Since $q_n(x)=q_n(z)$, there is a unique
$\sigma\in\Sym_n$ with $z=x\cdot\sigma$. Replacing $x$ by $x\cdot h$
replaces $\sigma$ by $i_{\ba}(h)^{-1}\sigma$ and gives the same class
$[x,\sigma]$. This proves that the induced map to the pullback is
bijective on fibers, and it is an isomorphism of principal $\Sym_n$-covers
by equivariance.

By the first square, $\prod_i c_{a_i}\circ f_{\ba}$ classifies
$X_n\to Y_{\ba}$. Composing with $Bi_{\ba}$ classifies its extension
of structure group, which by the second square is also classified by
$c_n\circ u_{\ba}$. Isomorphic principal covers have homotopic
classifying maps.
\end{proof}

Thus the diagram classifies the full pullback $\Sym_n$-cover, including its different connected
components when $H_{\ba}$ is proper.

\begin{proposition}\label{prop:multinomial}
For every $\Z[\Sym_n]$-module $M$ and every $j>n-r$, the integer $N_{\ba}$
annihilates both images in \eqref{eq:maps}.
\end{proposition}

\begin{proof}
The product $\prod_iC_{a_i}$ has a finite CW model of dimension
\[
\sum_{i=1}^r(a_i-1)=n-r.
\]
Its homology and cohomology in degree $j>n-r$ therefore vanish for every local coefficient
system. By the diagram in Lemma~\ref{lem:factorization}, the composite
$u_{\ba}^*c_n^*$ factors through the degree-$j$ cohomology of
$\prod_i C_{a_i}$ with the induced local coefficients. Since this product
has a CW model of dimension $n-r<j$, we have $u_{\ba}^*c_n^*=0$. The cohomological transfer identity of Lemma~\ref{lem:transfer} gives
\[
N_{\ba}c_n^*=\tr_{u_{\ba}}\circ(u_{\ba}^*c_n^*)=0.
\]

For $z\in H_j(C_n;M)$, homological transfer gives
\[
N_{\ba}(c_n)_*z=(c_nu_{\ba})_*t_{u_{\ba}}(z)=0,
\]
where the last equality follows from the same factorization. Identifying $C_n$ with a classifying
space for $\Br_n$ proves both assertions.
\end{proof}

Recall that $\rho_n:\Br_n\twoheadrightarrow\Sym_n$ sends a braid to the
permutation of its strand endpoints. We will also use the group form of the factorization. Set $\Gamma_{\ba}=\rho_n^{-1}(H_{\ba})$. For each block, deleting all strands outside that block gives a braid
on the remaining strands. Together these deletions define a homomorphism
\(F_{\ba}:\Gamma_{\ba}\longrightarrow\prod_i\Br_{a_i}\).
The following diagram commutes.
\begin{equation}\label{eq:deletion}
\begin{tikzcd}[column sep=large,row sep=large]
\Gamma_{\ba}\arrow[r,"F_{\ba}"]\arrow[d,"\rho_n|_{\Gamma_{\ba}}"']
& \displaystyle\prod_i\Br_{a_i}\arrow[d,"\prod_i\rho_{a_i}"]\\
\Sym_n & H_{\ba}\arrow[l,"i_{\ba}"]
\end{tikzcd}
\end{equation}
The endpoint permutations preserve the blocks, so deletion is compatible with braid
composition. To see the splitting, choose disjoint open disks, one for each block, and place
the base configuration of each block in its disk. The inclusions of disk configuration spaces
into the corresponding plane configuration spaces are homotopy equivalences (a plane can be
compressed into a disk through embeddings). Juxtaposing braids supported in these disks gives a
section of $F_{\ba}$ with the indicated basepoints.

\section{The arithmetic of the transfer indices}\label{sec:arithmetic}

For $r\ge2$, the formula below is due to Ando--Hopkins--Strickland
\cite[Proposition~3.16, equivalently Proposition~A.10]{AHS}. The integer denoted $u_r(n)$ there is the greatest common divisor of
the multinomial coefficients with $r$ positive parts, hence is
$\Delta_{n,r}$. The case $r=1$ is immediate.
We give the elementary argument for completeness.

\begin{proposition}\label{prop:arithmetic}
For $1\leq r\leq n$, let
\[
\Delta_{n,r}
=\gcd_{\substack{a_1+\cdots+a_r=n\\a_i\ge1}}
  \frac{n!}{a_1!\cdots a_r!}
\]
as in \eqref{eq:delta}. Then for every prime $p$,
\[
v_p(\Delta_{n,r})
=\max\left\{0,\left\lceil\frac{r-D_p(n)}{p-1}\right\rceil\right\},
\]
where $D_p(n)$ is the sum of the base-$p$ digits of $n$.
\end{proposition}

\begin{proof}
Fix a prime $p$. Legendre's formula
\cite[Section~6.5]{AndreescuAndrica2009} states that
\[
v_p(m!)=\frac{m-D_p(m)}{p-1}.
\]
Applying it to $n!$ and to each $a_i!$, and using
$\sum_i a_i=n$, gives
\begin{equation}\label{eq:legendre}
v_p\left(\frac{n!}{a_1!\cdots a_r!}\right)
=\frac{\sum_iD_p(a_i)-D_p(n)}{p-1}.
\end{equation}
Since every $a_i$ is positive, $\sum_iD_p(a_i)\geq r$. The valuation is a nonnegative integer, which
proves the lower bound in \eqref{eq:valuation}. We construct a composition attaining that bound.

Put $D=D_p(n)$ and express $n$ as the sum of $D$ powers of $p$ prescribed by its digits.
Each exponent occurs at most $p-1$ times. If $D\geq r$, distribute these summands into $r$
nonempty groups and let $a_i$ be the group sums. There are no carries within any group, so
$\sum_iD_p(a_i)=D$ and the valuation is zero.

If $D<r$, let
\[
\ell=D+(p-1)\left\lceil\frac{r-D}{p-1}\right\rceil.
\]
By construction, $\ell$ is the smallest integer greater than or equal to $r$ congruent to
$D$ modulo $p-1$. Since $n\equiv D\pmod{p-1}$ and $n\geq r$, we have
$\ell\leq n$. Moreover, $\ell-(p-1)<r$ by minimality, so
$0\leq\ell-r<p-1$. As $\ell-r$ is an integer, this gives
$\ell-r+1\leq p-1$.

Starting with the $D$ original powers, replace a summand $p^k$, $k\geq1$,
by $p$ copies of $p^{k-1}$ until exactly $\ell$ summands remain. Each
replacement increases their number by $p-1$. As long as there are fewer
than $\ell\le n$ summands, at least one summand is greater than one and
can be split.

Combine any $\ell-r+1$ of these powers into one part, leaving all other
summands as individual parts. This gives $r$ positive parts. The
combined part contains at most $p-1$ powers, so each exponent occurs
at most $p-1$ times and no carries occur. Hence $\sum_iD_p(a_i)=\ell$,
and \eqref{eq:legendre} gives the required minimum. The minimizing
composition may depend on $p$, as is allowed when computing the
valuation of a greatest common divisor.
\end{proof}

\begin{proof}[Proof of Theorem~\ref{thm:annihilators}]
Proposition~\ref{prop:multinomial} shows that every multinomial coefficient in \eqref{eq:delta}
annihilates the two images. A B\'ezout combination therefore annihilates them by $\Delta_{n,r}$.
Proposition~\ref{prop:arithmetic} computes its valuations.
\end{proof}

For $r=2$, the valuation in \eqref{eq:valuation} equals one if $D_p(n)=1$ and zero otherwise,
proving \eqref{eq:binomial-gcd}. The integer $\Delta_{n,r}$ measures the gcd of the indices.
Whether a smaller integer annihilates a given image can also depend on the degree and the
coefficients.

\begin{corollary}\label{cor:coprime}
Let $s(n)=\min_{p\text{ prime}}D_p(n)$ as in \eqref{eq:digit-minimum}. For every $n\ge1$,
\[
 \Delta_{n,s(n)}=1.
\]
\end{corollary}
\begin{proof}
Since $s(n)\le D_p(n)$ for every prime $p$, Proposition \ref{prop:arithmetic} makes every prime valuation of
$\Delta_{n,s(n)}$ zero.
\end{proof}

\begin{corollary}\label{cor:vanishing}
Both maps in \eqref{eq:maps} vanish, for every $\Z[\Sym_n]$-module $M$, whenever $j>n-s(n)$.
\end{corollary}

\begin{proof}
Take $r=s(n)$ in Theorem~\ref{thm:annihilators} and use Corollary~\ref{cor:coprime}.
\end{proof}

\section{The exact homological genus}\label{sec:homological}

We construct a coefficient module that detects the last possible
nonzero degree in Corollary~\ref{cor:vanishing}.

\begin{lemma}\label{lem:prime-power}
If $m=p^k$ with $k\geq1$, there is a class
\[
  \alpha_m\in H^{m-1}(\Sym_m;\F_p^{\sgn})
  \qquad\text{with}\qquad \rho_m^*\alpha_m\ne0.
\]
For $m=1$, take $\alpha_1=1\in H^0(1;\F_p)$.
\end{lemma}

\begin{proof}
Vassiliev proves that $H^{m-1}(\Br_m;\Z^{\sgn})\cong\Z/p$ and
that $\rho_m^*$ with integral sign coefficients is surjective
\cite[Theorems~2.3.3--2.3.4]{Vassiliev}.
Choose a generator $\gamma_m\in H^{m-1}(\Br_m;\Z^{\sgn})$ and a
preimage $\widetilde\alpha_m\in H^{m-1}(\Sym_m;\Z^{\sgn})$ under
\[
\rho_m^*:H^{m-1}(\Sym_m;\Z^{\sgn})\longrightarrow
H^{m-1}(\Br_m;\Z^{\sgn}).
\]
Write $\operatorname{red}_p$ for the map induced by reduction modulo
$p$ on coefficients. The short exact sequence of sign modules
\[
0\longrightarrow\Z^{\sgn}\xrightarrow{\cdot p}\Z^{\sgn}
\xrightarrow{\bmod p}\F_p^{\sgn}\longrightarrow0
\]
gives the following exact segment in braid group cohomology:
\[
H^{m-1}(\Br_m;\Z^{\sgn})
\xrightarrow{\cdot p} H^{m-1}(\Br_m;\Z^{\sgn})
\xrightarrow{\operatorname{red}_p} H^{m-1}(\Br_m;\F_p^{\sgn}).
\]
Multiplication by $p$ is zero on $H^{m-1}(\Br_m;\Z^{\sgn})\cong\Z/p$,
so exactness makes $\operatorname{red}_p$ injective in this degree.
Naturality of change of coefficients gives the commutative square
\[
\begin{tikzcd}[column sep=large,row sep=large]
H^{m-1}(\Sym_m;\Z^{\sgn})
  \arrow[r,two heads,"\rho_m^*"]\arrow[d,"\operatorname{red}_p"']
& H^{m-1}(\Br_m;\Z^{\sgn})\arrow[d,hook,"\operatorname{red}_p"]\\
H^{m-1}(\Sym_m;\F_p^{\sgn})\arrow[r,"\rho_m^*"']
& H^{m-1}(\Br_m;\F_p^{\sgn}).
\end{tikzcd}
\]
Set $\alpha_m=\operatorname{red}_p(\widetilde\alpha_m)$. Following the
two paths from $\widetilde\alpha_m$ gives
$\rho_m^*\alpha_m=\operatorname{red}_p(\gamma_m)\ne0$,
since $\gamma_m\ne0$ and the right vertical map is injective.
\end{proof}

\begin{proposition}\label{prop:nonvanishing}
For every prime $p$ and every $n\ge2$, the map $\rho_n^*$ is nonzero
in degree $n-D_p(n)$ for a finite-dimensional $\F_p[\Sym_n]$-module
coinduced from a one-dimensional module of a Young subgroup.
\end{proposition}

\begin{proof}
Write $n=a_1+\cdots+a_r$ as the sum of the $r=D_p(n)$ powers of $p$
specified by its digits. Put
\[
 G=\Sym_n,\quad H=\prod_i\Sym_{a_i},\quad Q=\prod_i\Br_{a_i},
 \quad \Gamma=\rho_n^{-1}(H),\quad d=n-r.
\]
Let $A$ be the restriction of $\F_p^{\sgn}$ to $H$. It is the
external tensor product of the sign modules on the blocks. Hence
Lemma~\ref{lem:prime-power} gives an external product
\[
 \alpha=\alpha_{a_1}\times\cdots\times\alpha_{a_r}\in H^d(H;A).
\]
Its pullback to $Q$ is the external product of the nonzero classes
$\rho_{a_i}^*\alpha_{a_i}$, which is nonzero by the K\"unneth formula
over $\F_p$. The block-deletion map $\Gamma\to Q$ in
\eqref{eq:deletion} has a section. Its pullback in cohomology is
therefore injective, so $(\rho_n|_\Gamma)^*\alpha\ne0$.

The product $\alpha$ is a class on the subgroup $H$. To obtain a class on $G$,
take
\[
 M_p=\Coind_H^G A\cong\F_p^{\sgn}\otimes_{\F_p}\F_p[G/H].
\]
The displayed isomorphism follows since the sign module extends to
$G$ and $G/H$ is finite. As $\rho_n$ induces a bijection
$\Br_n/\Gamma\cong G/H$, its pullback identifies $M_p$ with
$\Coind_\Gamma^{\Br_n} A$. Shapiro's lemma
\cite[Proposition~III.6.2]{Brown} gives the vertical isomorphisms in
\[
\begin{tikzcd}[column sep=large]
 H^d(G;M_p)\arrow[r,"\rho_n^*"]\arrow[d,"\cong"']
  &H^d(\Br_n;M_p)\arrow[d,"\cong"]\\
 H^d(H;A)\arrow[r,"(\rho_n|_\Gamma)^*"']
  &H^d(\Gamma;A).
\end{tikzcd}
\]
The square commutes because restriction to the subgroup and evaluation
at the identity, which define the Shapiro map on cochains, commute
with pullback along $\rho_n$. The inverse Shapiro image of $\alpha$
is thus detected on $\Br_n$.
\end{proof}

\begin{proof}[Proof of Theorem~\ref{thm:homological}]
For $n=1$, we have $\Br_1=\Sym_1=1$ and $h(q_1)=1$.
For $n\ge2$, Corollary~\ref{cor:vanishing} gives
$h(q_n)\le n-s(n)+1$. A prime $p$ attaining $s(n)$ gives the reverse
inequality by Proposition~\ref{prop:nonvanishing}.
\end{proof}

\begin{remark}\label{rem:sharpness}
If $n=p^k$ with $k\ge1$, the digit decomposition has one block and
$M_p=\F_p^{\sgn}$. The integral sign module detects an image of
order $p$ in degree $n-1$ by Lemma~\ref{lem:prime-power} and its
proof. Thus $\Delta_{n,2}=p$ is the least positive integer
annihilating the top-degree cohomological image for every module.
\end{remark}

\section{Joins and descent of sections}\label{sec:stable}

For a finite group $G$, let $G^{*d}$ be the join of $d$ copies of $G$ with its diagonal left
action. If $P\to B$ is a principal right $G$-cover, Schwarz's join criterion gives
\begin{equation}\label{eq:join-criterion}
 g(P\to B)\le d\quad\Longleftrightarrow\quad
 P\times_G G^{*d}\longrightarrow B\text{ admits a section}.
\end{equation}
Indeed, a partition of unity subordinate to $d$ open sets carrying local sections gives their
join. Conversely, wherever the $i$th join coordinate is positive, its label selects a point of
the covering. These $d$ open sets cover $B$ \cite[Part~I, Chapter~III, \S~1, Theorem~3]{Schwarz}. The join of $d$ nonempty discrete
spaces is $(d-2)$-connected \cite[Lemma~2.3]{Milnor1956UniversalII}.

\begin{proposition}[Descent through coverings of coprime degrees]\label{prop:geometric-descent}
Let $p:E\to B$ be a locally trivial bundle with $r$-connected CW fiber, $r\ge1$. Suppose that
$B$ has the homotopy type of a finite connected CW complex of dimension at most $2r+1$. Let
$u_i:B_i\to B$ be finite coverings of degrees $N_i$, $1\le i\le\ell$, with
$\gcd(N_1,\dots,N_\ell)=1$. If every pullback $u_i^*p$ admits a section, then $p$ admits a
section.
\end{proposition}

\begin{proof}
By homotopy invariance, we may replace $B$ by a finite connected CW complex of dimension at most $2r+1$.
Write $F_b=p^{-1}(b)$.
For each $i$, let $s_i:B_i\to u_i^*E$ be a section of the pullback bundle
$p_i:u_i^*E\to B_i$. Write $\operatorname{pr}_E:u_i^*E\to E$ for the
projection in the pullback square
\[
\begin{tikzcd}
u_i^*E
  \arrow[r, "\operatorname{pr}_E"]
  \arrow[d, "p_i"'] &
E \arrow[d, "p"] \\
B_i
  \arrow[r, "u_i"']
  \arrow[u, bend right=35, "s_i"'] &
B.
\end{tikzcd}
\qquad p_i\circ s_i=\id_{B_i}.
\]
We split the proof into three steps.

\smallskip\noindent\emph{1. A family of sphere maps of degree one.}
Choose integers $a_i$ with $\sum_i a_i N_i=1$. Form a covering $D\to B$ from
$|a_i|$ copies of each $B_i$, giving each copy the sign of $a_i$ and omitting
terms with $a_i=0$. If $y\in D_b$ lies in a copy of $B_i$, let $y_i\in B_i$
be the corresponding point. Give $y$ the sign
$\varepsilon_y=\operatorname{sgn}(a_i)$ and the label
\[
 \sigma(y)=\operatorname{pr}_E\bigl(s_i(y_i)\bigr).
\]
Since $p_i\circ s_i=\id_{B_i}$, the pullback square gives
$p(\sigma(y))=u_i(y_i)=b$, so $\sigma(y)\in F_b$. On each copy of $B_i$
the label varies continuously, being given by $\operatorname{pr}_E\circ s_i$
under the identification with $B_i$. Thus $\sigma:D\to E$ is a continuous
map over $B$. The signs satisfy $\sum_{y\in D_b}\varepsilon_y=1$.

Let $V_b=\mathbb R[D_b]\oplus\mathbb R$, where the sheets give the orthonormal basis
$(e_y)_{y\in D_b}$ of the first summand. These spaces form a real vector bundle of constant
rank \[
 k=1+|D_b|=1+\sum_{i=1}^{\ell}|a_i|N_i.
\] In the one-point compactification $S^{V_b}$ take the open balls of radius $1/3$
centered at the $e_y$. Collapse their complement to infinity and identify each ball radially
with $V_b$ by $e_y+w\mapsto w/(1/3-\|w\|)$. On the negative sheets compose with reflection
in the last real coordinate. This gives a pointed map
\[
 U_b:S^{V_b}\longrightarrow S^{V_b},\qquad
 \deg(U_b)=\sum_{y\in D_b}\varepsilon_y=1.
\]

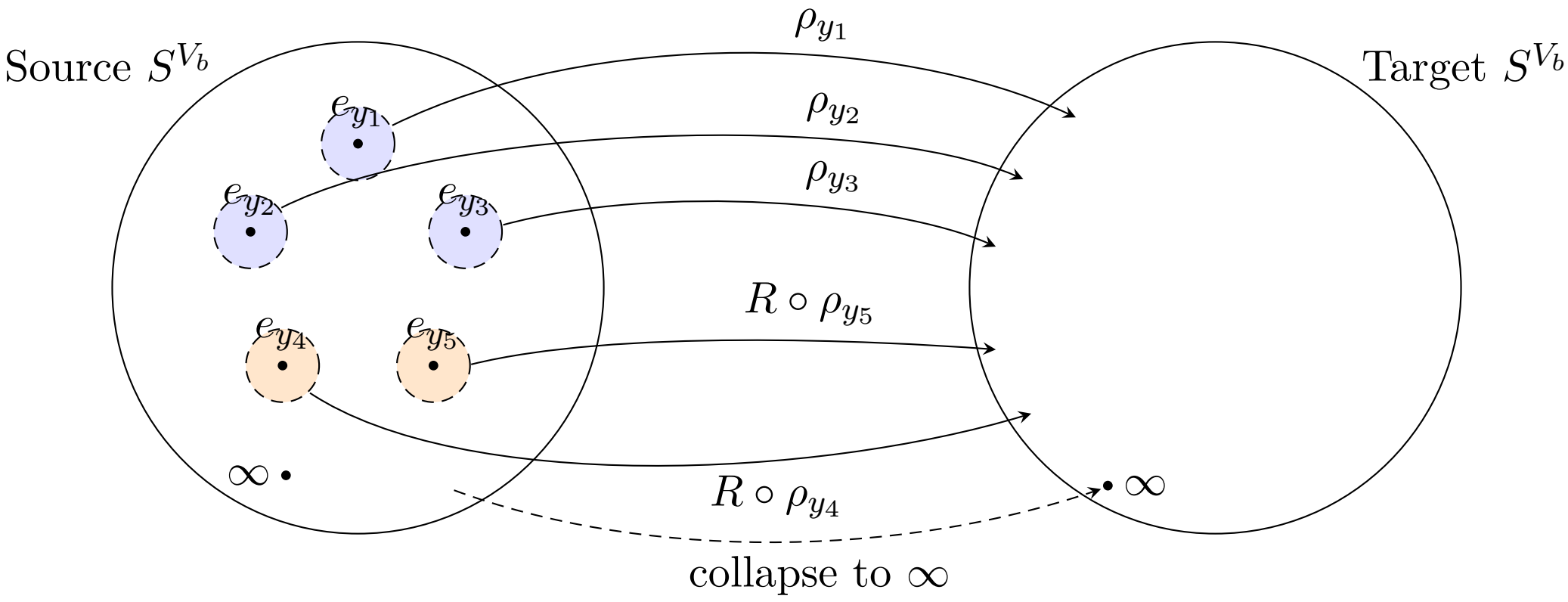
\begin{figure}[htbp]
\centering
\begin{tikzpicture}[>=stealth]
  \draw (0,0) circle[radius=2.15cm];
  \draw (7.5,0) circle[radius=2.15cm];
\node[anchor=north west, inner sep=0pt] at (-3.10,2.15){Source $S^{V_b}$};
\node[anchor=north east, inner sep=0pt] at (10.60,2.15){Target $S^{V_b}$};

  \foreach \i/\x/\y/\shade in {
    1/0/1.26/blue!12,
    2/-.94/.49/blue!12,
    3/.94/.49/blue!12,
    4/-.66/-.68/orange!20,
    5/.66/-.68/orange!20
  } {
    \filldraw[fill=\shade,draw=black,densely dashed]
      (\x,\y) circle[radius=.32cm];
    \fill (\x,\y) circle[radius=1.2pt]
      node[above=0pt] {$e_{y_{\i}}$};
  }

  \draw[->] (.30,1.42) .. controls (2.05,2.28) and (4.72,2.22) ..
    (6.28,1.49) node[pos=.61,above] {$\rho_{y_1}$};
  \draw[->] (-.67,.70) .. controls (.78,1.43) and (4.48,1.54) ..
    (5.82,.95) node[pos=.71,above] {$\rho_{y_2}$};
  \draw[->] (1.27,.55) .. controls (2.64,.92) and (4.69,.75) ..
    (5.58,.36) node[pos=.62,above] {$\rho_{y_3}$};

  \draw[->] (-.42,-.92) .. controls (.91,-1.80) and (4.00,-1.67) ..
    (5.89,-1.10) node[pos=.66,below] {$R\circ\rho_{y_4}$};
  \draw[->] (.99,-.67) .. controls (2.24,-.36) and (4.50,-.46) ..
    (5.58,-.54) node[pos=.62,above] {$R\circ\rho_{y_5}$};

  \fill (-.63,-1.64) circle[radius=1.2pt] node[left] {$\infty$};
  \fill (6.56,-1.73) circle[radius=1.2pt] node[right] {$\infty$};
  \draw[->,densely dashed] (.84,-1.77)
    .. controls (2.44,-2.36) and (4.62,-2.39) ..
    (6.50,-1.76) node[pos=.58,below] {collapse to $\infty$};
\end{tikzpicture}
\caption{An example of $U_b$ with three positive sheets $y_1,y_2,y_3$ and
two negative sheets $y_4,y_5$. Here $\rho_y$ is the radial homeomorphism
from the open ball centered at $e_y$ onto $V_b\subset S^{V_b}$, and $R$
is reflection in the last coordinate. The complement of the five open
balls, including their boundaries, maps to $\infty$. The degree is
$3-2=1$.}
\label{fig:degree-one-map}
\end{figure}

% versione 1
%The formula commutes with permutations of the sheets preserving their signs, so the maps vary continuously over $B$.

%versione 2
%To check that the maps $U_b$ define a continuous map of sphere bundles over $B$, choose local trivializations of $D\to B$ that label the sheets together with their signs. In each such trivialization, the construction gives the same pointed map on every fiber. On an overlap, a change of labeling induces an orthogonal map $A$ that permutes the basis vectors $e_y$, preserves their signs, and fixes the last real coordinate. Thus $A$ carries each ball to the ball with the corresponding center, commutes with the radial rescaling and the reflection in the last coordinate, and fixes the point at infinity. If $U$ and $U'$ denote the formulas in the two trivializations, this gives $A\circ U=U'\circ A$. Hence the local maps agree under the transition maps and define a continuous map of sphere bundles over $B$.

%versione 3
Over each trivializing neighborhood of \(D\to B\), number the sheets with the positive ones first. In these coordinates the formula defines a continuous map \(u:S^k\to S^k\) independent of \(b\). On the overlap of two such neighborhoods, the two local numberings differ by a sign-preserving permutation. The induced isometry carries each ball to the corresponding ball, preserves the radial formula, and commutes with reflection in the last coordinate. The local maps therefore agree under the transition maps and define a continuous map \(U:S^V\to S^V\) over \(B\).

\smallskip\noindent\emph{2. A path made from the given sections.}
Let $SF_b$ be the unreduced suspension with south pole $s_-$ as basepoint and north pole
$s_+$. 
Let $\mathcal M\to B$ be the bundle of pointed mapping spaces with fibers
\[
 \mathcal M_b=\operatorname{Map}_*(S^{V_b},S^{V_b}\wedge SF_b),
\]
with the compact-open topology in the local trivializations induced by
$V$ and $p$. Write $c_b$ for the constant map at the basepoint and put
$f_b(z)=U_b(z)\wedge s_+$. Define
\[
 P_b=\{\eta\in\operatorname{Map}(I,\mathcal M_b)
           \mid \eta(0)=c_b,\ \eta(1)=f_b\},
 \qquad
 P=\bigsqcup_{b\in B}P_b.
\]
We give $P$ the subspace topology from the space of paths in $\mathcal M$
that stay in a single fiber, with the compact-open topology. The
projection $P\to B$ sends a path in $P_b$ to $b$.

The map $\sigma:D_b\to F_b$ defined in the previous step determines a path
$\gamma_b\in P_b$ by
\[
 \gamma_b(t)(z)=
 \begin{cases}
 U_b(z)\wedge[\sigma(y),t],
    & z\text{ in the ball of radius $1/3$ centered at }e_y,\\
 *,
    & z\text{ outside the balls}.
 \end{cases}
\]

\begin{figure}[htbp]
\centering
\begin{tikzpicture}[>=stealth]
\node[anchor=north west, inner sep=0pt] at (-3,1.75){Domain $S^{V_b}$};
\draw (0,0) circle[radius=1.75cm];
  \foreach \i/\x/\y/\tone in {
    1/0/1.04/blue,
    2/-.77/.38/blue,
    3/.77/.38/blue,
    4/-.56/-.65/orange,
    5/.56/-.65/orange%
  } {
    \filldraw[fill=\tone!15,draw=\tone!75!black,densely dashed]
      (\x,\y) circle[radius=.30cm] node {$e_{y_{\i}}$};
  }
  \fill (-.78,-1.15) circle[radius=1.2pt] node[below] {$\infty$};

  \begin{scope}[xshift=8cm]
    \node[anchor=north east, inner sep=0pt] at (3.2,1.65){Suspension $SF_b$};
    \coordinate (south) at (0,-1.49);
    \coordinate (north) at (0,1.49);
    \draw[gray]
      (south) .. controls (-2.05,-.76) and (-2.05,.76) .. (north)
              .. controls (2.05,.76) and (2.05,-.76) .. (south);
    \draw[gray,densely dashed] (-1.54,0) -- (1.70,0)
      node[right,text=black] {$t$};

    \foreach \i/\offset/\tone in {
      1/-1.50/blue,
      2/-.75/blue,
      3/0/blue,
      4/.75/orange,
      5/1.50/orange%
    } {
      \draw[\tone!75!black] (south)
        .. controls (\offset,-.76) and (\offset,.76) .. (north)
        coordinate[pos=.5] (meridian-\i);
      \fill[\tone!75!black] (meridian-\i) circle[radius=1.6pt]
        node[above=2pt,fill=white,inner sep=1pt] {$\i$};
    }
    \fill (north) circle[radius=1.3pt] node[above] {$s_+$};
    \fill (south) circle[radius=1.3pt] node[below] {$s_-$};
  \end{scope}

  \draw[->] (2.08,0) .. controls (3.15,.42) and (5.00,.42) .. (6.12,0)
    node[midway,above] {Second smash factor}
    node[midway,below=4pt] {$[\sigma(y_i),t]$};
\end{tikzpicture}
\caption{At time $t$, the ball centered at $e_{y_i}$ uses the point
$[\sigma(y_i),t]$ on meridian $i$ as the second smash factor. For $z$ in
that ball, $\gamma_b(t)(z)=U_b(z)\wedge[\sigma(y_i),t]$. The meridians
run from $s_-$ to $s_+$, and $\gamma_b(t)(z)=*$ for $z$ outside the
balls.}
\label{fig:path-from-sections}
\end{figure}
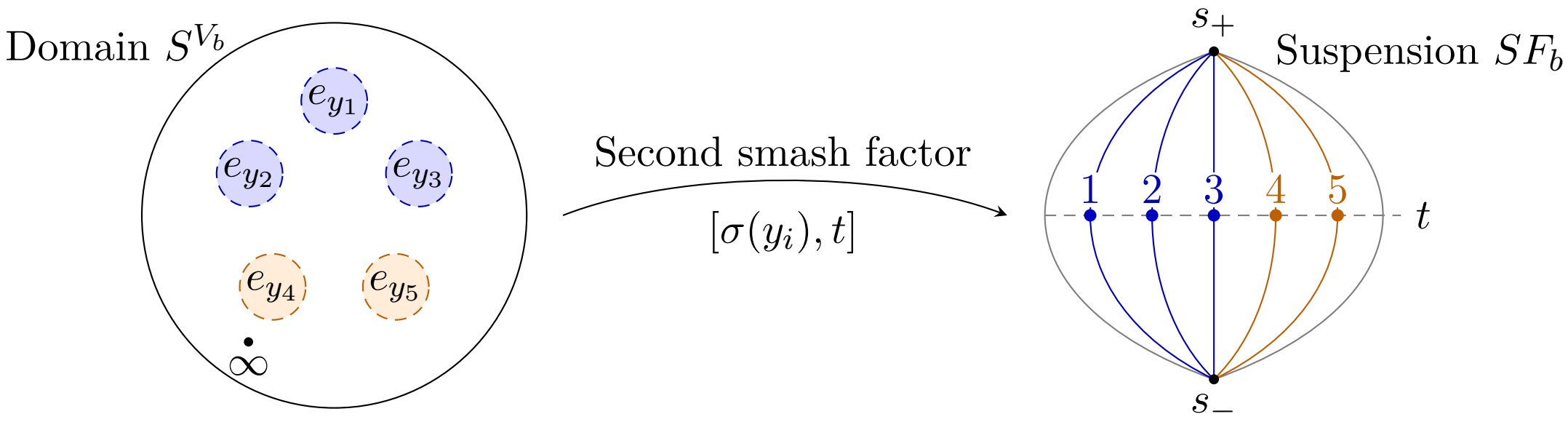
Here $t\mapsto[x,t]$ is the meridian through $x$. Its endpoints are $s_-$
and $s_+$, so $\gamma_b(0)=c_b$ and $\gamma_b(1)=f_b$. The first formula
extends by the basepoint to the boundary of each ball. In local
trivializations the formula is jointly continuous in $b$, $t$, and $z$
and is independent of the labeling of the sheets. Since $I$ and the
source sphere are compact Hausdorff, the compact-open topology then
makes $b\mapsto\gamma_b$ continuous. Thus $\gamma$ is a section of
$P\to B$.
%\todo{$P$ è l'unione dei $P_b$ al variare di $b \in B$} 
Using the same meridian on every ball gives a map $J:E\to P$
over $B$ whose restriction to each fiber is given by
\[
 J_b:F_b\longrightarrow P_b,\qquad
 J_b(x)(t)(z)=U_b(z)\wedge[x,t],
 \qquad x\in F_b,\quad t\in I=[0,1],\quad z\in S^{V_b}.
\]

\smallskip\noindent\emph{3. Lifting the path section.}
To compute the connectivity of $J_b:F_b\to P_b$, fix $b\in B$,
write $F=F_b$, and choose a vertex $x_0\in F$.
Collapsing its meridian, a contractible CW subcomplex of $SF$, gives a pointed homotopy
equivalence $SF\to\Sigma(F,x_0)$ that identifies the two poles. It takes both prescribed
endpoints in the definition of $P_b$ to the constant map and induces a homotopy
equivalence $P_b\simeq\Omega^{k+1}\Sigma^{k+1}(F,x_0)$ by the endpoint fibration for paths.
Under this equivalence $J_b$ is the iterated suspension--loop unit followed by precomposition
with $\id_{S^1}\wedge U_b$ on the loop parameters. This self-map of $S^{k+1}$ has degree one
and is pointed homotopic to the identity on the chosen fiber. 
On $\pi_i$, the iterated suspension--loop unit is the composite of the
suspension homomorphisms
\[
 \pi_{i+m}\!\left(\Sigma^m(F,x_0)\right)
 \longrightarrow
 \pi_{i+m+1}\!\left(\Sigma^{m+1}(F,x_0)\right),
 \qquad 0\le m\le k.
\]
Since $\Sigma^m(F,x_0)$ is $(r+m)$-connected, Freudenthal's suspension
theorem \cite[Corollary~4.24]{Hatcher2002} makes the $m$th homomorphism
an isomorphism for $i+m\le 2(r+m)$ and a surjection for
$i+m=2(r+m)+1$. Thus every factor is an isomorphism for $i\le 2r$.
For $i=2r+1$, the first factor is surjective and all subsequent factors
are isomorphisms. Hence $J_b:F_b\rightarrow P_b$ is $(2r+1)$-connected.

Let $q:M_B(J)\to P$ be the fiberwise mapping-path fibration of $J:E\to P$, where
\[
 M_B(J)=\{(x,\lambda)\mid x\in E,\ \lambda:[0,1]\to P_{p(x)},\
                  \lambda(0)=J(x)\},
 \qquad q(x,\lambda)=\lambda(1).
\]
Pull back $q$ along the section $\gamma:B\to P$ to obtain the cartesian square
\[
\begin{tikzcd}
 \gamma^*M_B(J) \arrow[r] \arrow[d,"\pi"'] & M_B(J) \arrow[d,"q"] \\
 B \arrow[r,"\gamma"'] & P .
\end{tikzcd}
\]
The fiber of $\pi$ over $b$ consists of pairs $(x,\lambda)$ with $x\in F_b$
and $\lambda$ a path in $P_b$ from $J_b(x)$ to $\gamma_b$. This is the homotopy
fiber of $J_b$ over $\gamma_b$, hence it is $2r$-connected. 
Recall that, by our initial reduction, $B$ is a CW complex of dimension at most $2r+1$.
Choose a point over each vertex of $B$. A section of $\pi$ then extends over
the positive-dimensional cells in order of dimension, since for $j\le 2r+1$
each boundary map from $S^{j-1}$ into the fiber is nullhomotopic.
Composing the resulting section with the projection
$\gamma^*M_B(J)\to E$, $(b,(x,\lambda))\mapsto x$, gives a section of $p$.
\end{proof}

The stable interpretation of this descent uses the section obstruction of Klein and Williams
\cite[Definition~3.4 and Corollary~3.5]{KleinWilliams2007} and the projection formula for
the fiberwise transfer \cite[Part~II, Proposition~6.16]{CrabbJames1998}. For sphere bundles of
vector bundles, Crabb gives the corresponding descent argument in
\cite[Propositions~4.1--4.2]{CrabbMultivalued}.

\section{The exact Schwarz genus}\label{sec:exact}

\begin{lemma}\label{lem:block-sections}
Let $\ba=(a_1,\ldots,a_t)$ be a positive composition of $n$. If $d\ge3$ and $n-t\le d-1$, the
pullback of the $d$-fold join bundle of $q_n$ along $u_{\ba}:Y_{\ba}\to C_n$ admits a section.
\end{lemma}
\begin{proof}
By Lemma~\ref{lem:factorization}, this join bundle over $Y_{\ba}$ is pulled back from the
associated bundle with fiber $\Sym_n^{*d}$ over $\prod_i C_{a_i}$. The product has a CW model
of dimension $n-t$. Since the fiber is $(d-2)$-connected, a section extends over every cell of
dimension at most $d-1$. Pull back such a section from the product.
\end{proof}

\begin{lemma}\label{lem:stable-range}
For every $n\ge2$, one has $2s(n)\le n$.
\end{lemma}
\begin{proof}
Choose a prime divisor $p$ of $n$. Multiplication by $p$ shifts the base-$p$ digits, so
$s(n)\le D_p(n)=D_p(n/p)\le n/p\le n/2$.
\end{proof}

\begin{proof}[Proof of Theorem~\ref{thm:schwarz}]
Put $s=s(n)$ and $d=n-s+1$. Theorem~\ref{thm:homological} and $h(q_n)\le g(q_n)$ give the lower
bound $g(q_n)\ge d$. For $n=1,2$ the dimension bound \eqref{eq:dimension-bound} gives equality.
Assume $n\ge3$, so $d\ge3$ by Lemma~\ref{lem:stable-range}.

For each prime $p\le n$, use the $D_p(n)$ powers of $p$ given by the digits of $n$ as block
sizes. The product base has homotopy dimension $n-D_p(n)\le d-1$, so the corresponding Young
covering carries a section of the pulled-back $d$-fold join by Lemma~\ref{lem:block-sections}.
Its degree is prime to $p$ by \eqref{eq:legendre}. All these degrees divide $n!$. A prime
dividing their gcd would therefore be at most $n$ and would fail to divide the degree of its
own covering. Thus the gcd is one.

The join fiber is $r$-connected for $r=d-2=n-s-1\ge1$. By Lemma~\ref{lem:stable-range}, the CW
dimension of the base satisfies
\[
 n-1\le 2(n-s-1)+1=2r+1.
\]
Proposition~\ref{prop:geometric-descent} gives a section of the join over $C_n$. Now
\eqref{eq:join-criterion} gives $g(q_n)\le d$.
\end{proof}

\begin{remark}\label{rem:digital-covers}
One can also use just the coverings with exactly $s(n)$ blocks. Each associated product has a
CW model of dimension $d-1$, and their degrees have greatest common divisor $\Delta_{n,s(n)}=1$
by Corollary~\ref{cor:coprime}.
\end{remark}

\section{Examples and comparison with Arone's calculation}\label{sec:examples}

\subsection{Prime powers and the first nonmaximal values}
If $n=p^k$, then $s(n)=1$ and $g(q_n)=n$.
If $n=2p^k$ with $p$ odd, then $D_p(n)=2$ and $n$ is not a prime
power, so $s(n)=2$ and $g(q_n)=n-1$.
For odd $n>1$ that is not a prime power, $s(n)=2$ if and only if $n=2^a+1$
for some $a\ge1$. Indeed, $D_p(n)\equiv n\pmod2$ for odd $p$, so only the
binary expansion can have digit sum two, and its units digit must be one. For example,
\[
 33=3\cdot11=2^5+1,
 \qquad s(33)=2,
 \qquad g(q_{33})=32.
\]

\subsection{Degree eighteen and Arone's conjecture}

The smallest integer of the form $n=2p^k$, with $p$ an odd prime
and $k\ge2$, is $n=18=2\cdot3^2$. Our formula gives
\begin{equation}\label{eq:eighteen}
 g(q_{18})=17.
\end{equation}
Here the upper bound already follows from primary obstruction
theory. The two-block coverings corresponding to $a=1,2,9$ have
indices
\[
 \binom{18}{1}=18,\qquad
 \binom{18}{2}=153,\qquad
 \binom{18}{9}=48620,
 \qquad\gcd(18,153,48620)=1.
\]
In particular, $\Delta_{18,2}=1$. By
Theorem~\ref{thm:annihilators}, with $r=2$, the homomorphism
\[
 \rho_{18}^*:H^{17}(\Sym_{18};M)
 \longrightarrow H^{17}(\Br_{18};M)
\]
is therefore zero for every $\Z[\Sym_{18}]$-module $M$.
Schwarz's cohomological criterion
then gives $g(q_{18})<18$, independently of
Proposition~\ref{prop:geometric-descent}.
Since $D_3(18)=2$, Proposition~\ref{prop:nonvanishing}
gives $h(q_{18})\ge17$, hence $g(q_{18})\ge17$.

Let $L_n=H^{n-1}(X_n;\Z)$ with its natural $\Sym_n$-action.
Arone proved
\[
 H_{17}(\Sym_{18};L_{18})\ne0
\]
and conjectured that nonvanishing of $H_{n-1}(\Sym_n;L_n)$
implies $g(q_n)=n$
\cite[Theorem~1.5(2) and Conjecture~1.6]{Arone}.
Equation~\eqref{eq:eighteen} disproves that implication.
Indeed, although the target group is nonzero,
Theorem~\ref{thm:annihilators} with $r=2$ gives
\[
 \im\bigl(H_{17}(\Br_{18};L_{18})
       \longrightarrow H_{17}(\Sym_{18};L_{18})\bigr)=0.
\]
This agrees with the image criterion of
De Concini--Procesi--Salvetti,
as stated in \cite[Theorem~1.2]{Arone}.

\bibliographystyle{alpha}
\bibliography{biblio}

@article{AHS,
  author    = {Ando, M. and Hopkins, M. J. and Strickland, N. P.},
  title     = {Elliptic spectra, the {Witten} genus and the theorem of the cube},
  journal   = {Invent. Math.},
  fjournal  = {Inventiones Mathematicae},
  volume    = {146},
  number    = {3},
  pages     = {595--687},
  year      = {2001},
  doi       = {10.1007/s002220100175},
  zblnumber = {1031.55005},
  zbmathid  = {1777224},
  zbmath    = {https://zbmath.org/1777224}
}

@incollection{Arone,
  author    = {Arone, G.},
  title     = {A note on the homology of {$\Sigma_n$}, the {Schwartz} genus,
               and solving polynomial equations},
  editor    = {Arlettaz, Dominique and Hess, Kathryn},
  booktitle = {An alpine anthology of homotopy theory},
  series    = {Contemporary Mathematics},
  volume    = {399},
  publisher = {American Mathematical Society},
  address   = {Providence, RI},
  pages     = {1--10},
  year      = {2006},
  doi       = {10.1090/conm/399/07509},
  zblnumber = {1098.55013},
  zbmathid  = {5035853},
  zbmath    = {https://zbmath.org/5035853}
}

@article{DCPS,
  author    = {De Concini, C. and Procesi, C. and Salvetti, M.},
  title     = {On the equation of degree 6},
  journal   = {Comment. Math. Helv.},
  fjournal  = {Commentarii Mathematici Helvetici},
  volume    = {79},
  number    = {3},
  pages     = {605--617},
  year      = {2004},
  doi       = {10.1007/s00014-004-0809-x},
  zblnumber = {1066.55013},
  zbmathid  = {2113907},
  zbmath    = {https://zbmath.org/2113907}
}

@article{Karasev,
  author    = {Karasev, R. N.},
  title     = {The genus and the category of configuration spaces},
  journal   = {Topology Appl.},
  fjournal  = {Topology and its Applications},
  volume    = {156},
  number    = {14},
  pages     = {2406--2415},
  year      = {2009},
  doi       = {10.1016/j.topol.2009.06.012},
  zblnumber = {1175.57026},
  zbmathid  = {5597518},
  zbmath    = {https://zbmath.org/5597518}
}

@article{MSV,
  author    = {Moroni, D. and Salvetti, M. and Villa, A.},
  title     = {The genus of the configuration spaces for {Artin} groups of affine type},
  journal   = {Atti Accad. Naz. Lincei, Cl. Sci. Fis. Mat. Nat., IX. Ser.,
               Rend. Lincei, Mat. Appl.},
  fjournal  = {Atti della Accademia Nazionale dei Lincei.
               Classe di Scienze Fisiche, Matematiche e Naturali. Serie IX.
               Rendiconti Lincei. Matematica e Applicazioni},
  volume    = {25},
  number    = {3},
  pages     = {233--248},
  year      = {2014},
  doi       = {10.4171/RLM/676},
  zblnumber = {1304.55007},
  zbmathid  = {6363536},
  zbmath    = {https://zbmath.org/6363536}
}

@incollection{Roth,
  author    = {Roth, F.},
  title     = {On the category of {Euclidean} configuration spaces and associated fibrations},
  editor    = {Iwase, Norio and Kohno, Toshitake and Levi, Ran
               and Tamaki, Dai and Wu, Jie},
  booktitle = {Groups, homotopy and configuration spaces},
  series    = {Geometry and Topology Monographs},
  volume    = {13},
  publisher = {Geometry \& Topology Publications},
  address   = {Coventry},
  pages     = {447--461},
  year      = {2008},
  doi       = {10.2140/gtm.2008.13.447},
  zblnumber = {1145.55003},
  zbmathid  = {5261784},
  zbmath    = {https://zbmath.org/5261784}
}

@article{Salvetti,
  author    = {Salvetti, M.},
  title     = {Topology of the complement of real hyperplanes in {$\mathbb{C}^N$}},
  journal   = {Invent. Math.},
  fjournal  = {Inventiones Mathematicae},
  volume    = {88},
  pages     = {603--618},
  year      = {1987},
  doi       = {10.1007/BF01391833},
  zblnumber = {0594.57009},
  zbmathid  = {3956003},
  zbmath    = {https://zbmath.org/3956003}
}

@article{Schwarz,
  author    = {\v{S}varc, A. S.},
  title     = {The genus of a fiber space. {I}, {II}},
  journal   = {Transl., Ser. 2, Am. Math. Soc.},
  fjournal  = {Translations. Series 2. American Mathematical Society},
  volume    = {55},
  pages     = {49--140},
  year      = {1966},
  doi       = {10.1090/trans2/055/03},
  zblnumber = {0178.26202},
  zbmathid  = {3285043},
  zbmath    = {https://zbmath.org/3285043}
}

@article{Vassiliev,
  author    = {Vasil'ev, V. A.},
  title     = {Braid group cohomologies and algorithm complexity},
  journal   = {Funct. Anal. Appl.},
  fjournal  = {Functional Analysis and its Applications},
  volume    = {22},
  number    = {3},
  pages     = {182--190},
  year      = {1988},
  doi       = {10.1007/BF01077624},
  zblnumber = {0674.68040},
  zbmathid  = {4104393},
  zbmath    = {https://zbmath.org/4104393}
}

@book{Brown,
 author = {Brown, K. S.},
 title = {Cohomology of groups},
 fseries = {Graduate Texts in Mathematics},
 series = {Grad. Texts Math.},
 issn = {0072-5285},
 volume = {87},
 year = {1982},
 publisher = {Springer-Verlag},
 address = {New York},
 doi = {10.1007/978-1-4684-9327-6},
 language = {English},
 zbMATH = {3935317},
 Zbl = {0584.20036}
}

@book{AndreescuAndrica2009,
  author    = {Andreescu, T. and Andrica, D.},
  title     = {Number Theory: Structures, Examples, and Problems},
  publisher = {Birkh{\"a}user},
  address   = {Boston},
  year      = {2009},
  isbn      = {978-0-8176-3245-8},
  doi       = {10.1007/b11856}
}

@article{Milnor1956UniversalII,
  author  = {Milnor, J.},
  title   = {Construction of universal bundles. {II}},
  journal = {Ann. of Math. (2)},
  volume  = {63},
  number  = {3},
  pages   = {430--436},
  year    = {1956},
  doi     = {10.2307/1970012}
}

@article{KleinWilliams2007,
  author  = {Klein, J. R. and Williams, E. B.},
  title   = {Homotopical intersection theory {I}},
  journal = {Geometry \& Topology},
  volume  = {11},
  year    = {2007},
  pages   = {939--977},
  doi     = {10.2140/gt.2007.11.939}
}

@book{CrabbJames1998,
  author    = {Crabb, M. and James, I.},
  title     = {Fibrewise Homotopy Theory},
  series    = {Springer Monographs in Mathematics},
  publisher = {Springer},
  address   = {London},
  year      = {1998},
  doi       = {10.1007/978-1-4471-1265-5}
}

@article{SalvettiArtin,
  author  = {Salvetti, M.},
  title   = {The homotopy type of {Artin} groups},
  journal = {Math. Res. Lett.}, volume = {1}, number = {5},
  pages = {565--577}, year = {1994}, doi = {10.4310/MRL.1994.v1.n5.a5}
}

@misc{CrabbMultivalued,
  author = {Crabb, M. C.},
  title = {Multivalued sections and self-maps of sphere bundles},
  howpublished = {\href{https://arxiv.org/abs/2208.09637}{arXiv:2208.09637v2}},
  year = {2024}
}

@book{Hatcher2002,
  author    = {Hatcher, A.},
  title     = {Algebraic Topology},
  publisher = {Cambridge University Press},
  address   = {Cambridge},
  year      = {2002},
  isbn      = {0-521-79540-0},
  url       = {https://pi.math.cornell.edu/~hatcher/AT/AT.pdf}
}

@article{Smale,
  AUTHOR = {Smale, S.},
     TITLE = {On the topology of algorithms. {I}},
   JOURNAL = {J. Complexity},
  FJOURNAL = {Journal of Complexity},
    VOLUME = {3},
      YEAR = {1987},
    NUMBER = {2},
     PAGES = {81--89},
      ISSN = {0885-064X},
   MRCLASS = {68Q05 (11Y16 12D99 58C30 65H05)},
  MRNUMBER = {907191},
MRREVIEWER = {Hale\ F.\ Trotter},
       DOI = {10.1016/0885-064X(87)90021-5},
       URL = {https://doi.org/10.1016/0885-064X(87)90021-5},
}

@article{DecSal,
    AUTHOR = {De Concini, C. and Salvetti, M.},
     TITLE = {Cohomology of {C}oxeter groups and {A}rtin groups},
   JOURNAL = {Math. Res. Lett.},
  FJOURNAL = {Mathematical Research Letters},
    VOLUME = {7},
      YEAR = {2000},
    NUMBER = {2-3},
     PAGES = {213--232},
      ISSN = {1073-2780},
   MRCLASS = {20J06 (20F55)},
  MRNUMBER = {1764318},
MRREVIEWER = {Ian\ J.\ Leary},
       DOI = {10.4310/MRL.2000.v7.n2.a7},
       URL = {https://doi.org/10.4310/MRL.2000.v7.n2.a7},
}

@misc{baris2026,
      title={The {V}assiliev--{K}arasev lower bound for the {S}chwarz genus of configuration spaces is sharp}, 
      author={N. Baris},
      howpublished = {\href{https://arxiv.org/abs/2612.29248}{arXiv:2612.29248}},
      year={2026},
      eprint={2612.29248},
      archivePrefix={arXiv},
      primaryClass={math.AT},
      url={https://arxiv.org/abs/2612.29248}, 
}
\end{document}